\documentclass[11pt,leqno,a4paper]{amsart}
\usepackage[T1]{fontenc}
\usepackage{lmodern,mathtools,amssymb,amscd,enumitem}
\usepackage[expansion=false]{microtype}
\usepackage[a4paper,textwidth=146mm,textheight=231mm,centering,
            headheight=14pt,headsep=18pt,footskip=27pt]{geometry}
\usepackage[unicode,hidelinks,
  pdftitle={Frobenius type semipositivity of tangent bundles of Fano manifolds},
  pdfauthor={Hao Max Sun},
  pdfsubject={Preliminary version},
  pdfkeywords={Frobenius type semipositivity, Fano manifold, tangent bundle, rational homogeneous space}]{hyperref}
\setlist[enumerate]{label=\textup{(\arabic*)},leftmargin=2.65em,topsep=3pt,itemsep=2pt,parsep=0pt}
\allowdisplaybreaks[1]
\newtheorem{theorem}{Theorem}[section]
\newtheorem{prop}[theorem]{Proposition}
\newtheorem{lem}[theorem]{Lemma}
\newtheorem{cor}[theorem]{Corollary}
\theoremstyle{definition}
\newtheorem{defn}[theorem]{Definition}

\newtheorem{rem}[theorem]{Remark}
\numberwithin{equation}{section}
\newcommand{\PP}{\mathbb P}
\newcommand{\CC}{\mathbb C}
\newcommand{\ZZ}{\mathbb Z}
\newcommand{\OO}{\mathcal O}
\newcommand{\DD}{\mathcal D}
\newcommand{\MC}{\mathcal M}
\newcommand{\VC}{\mathcal C}

\newcommand{\GG}{\mathrm{GG}}
\newcommand{\ft}{\ensuremath{F^t}\nobreakdash-semipositive}
\newcommand{\fgg}{\ensuremath{F^t\GG}\nobreakdash-semipositive}
\newcommand{\fg}{\ensuremath{F^1\GG}\nobreakdash-semipositive}
\newcommand{\plin}{\mathbb P_{\rm lin}}
\DeclareMathOperator{\Sym}{Sym}
\DeclareMathOperator{\Spec}{Spec}
\DeclareMathOperator{\Char}{Char}
\DeclareMathOperator{\Hom}{Hom}
\DeclareMathOperator{\Hilb}{Hilb}
\DeclareMathOperator{\Aut}{Aut}
\DeclareMathOperator{\im}{Im}
\DeclareMathOperator{\Gr}{Gr}
\DeclareMathOperator{\rk}{rk}
\DeclareMathOperator{\reg}{reg}
\DeclareMathOperator{\Proj}{Proj}
\DeclareMathOperator{\Br}{Br}
\newcommand{\arxiv}[1]{\href{https://arxiv.org/abs/#1}{arXiv:#1}}
\makeatletter
\renewcommand{\@biblabel}[1]{#1.}
\makeatother

\title[Fano manifolds with Frobenius semipositive tangent bundles]
{Fano manifolds with Frobenius semipositive tangent bundles}

\author{Xinyi Fang}
\address{Department of Mathematics, Shanghai Normal University, Shanghai 200234, People's Republic of China}
\email{xinyif@shnu.edu.cn}

\author{Hao Max Sun}
\address{Department of Mathematics, Shanghai Normal University, Shanghai 200234, People's Republic of China}
\email{hsun@shnu.edu.cn, hsunmath@gmail.com}


\begin{document}

\begin{abstract}
Let \(X\) be a complex Fano manifold and \(t\) a positive integer.
We show that \(T_X\) is \(F^t\)-semipositive if and only if \(X\) is
a product of projective spaces. We also show that \(T_X\) is
\(F^t\GG\)-semipositive if and only if \(X\) is a rational homogeneous
space.

\end{abstract}

\maketitle
\tableofcontents

\section{Introduction}\label{intro}

Let \(X\) be a complex smooth projective variety. If \(X\) is a
rational homogeneous space, then the tangent bundle \(T_X\) is
globally generated. In particular, \(T_X\) is nef. Campana and
Peternell \cite{CP} conjectured that a Fano manifold with
nef tangent bundle is a rational homogeneous space. We refer to
\cite{MOSWW} for the results on this conjecture and the geometry
of minimal rational curves on such manifolds. Jiang and Li \cite{JL} recently announced a proof of this conjecture.

In \cite{Sun} the second author introduced two notions of Frobenius type
semipositivity for coherent sheaves in characteristic zero.
Let \(t\) be a fixed positive integer, \(\OO_X(1)\) a very ample
line bundle on \(X\) and \(E\) a locally free sheaf on \(X\).
Roughly speaking, \(E\) is \ft{} if there exists an integer \(m\)
such that
\[
                  H^i(X_p,((F_{X_p}^t)^*E_p)(m-i))=0
\]
for any \(i>0\) and a general reduction modulo \(p\). We say that
\(E\) is \fgg{} if \(((F_{X_p}^t)^*E_p)(m)\) is globally generated
for some fixed \(m\) and a general reduction modulo \(p\). Here and throughout the paper the twist is taken after the
Frobenius pullback.

By \cite[Lemma 3.10 and Proposition 3.15]{Sun} we have the
following implications
\[
 \begin{gathered}
  E\text{ is globally generated}\ \Longrightarrow\
  E\text{ is }F^t\GG\text{-semipositive}\ \Longrightarrow\
  E\text{ is nef},\\
  E\text{ is }F^t\text{-semipositive}\ \Longrightarrow\
  E\text{ is }F^t\GG\text{-semipositive}.
 \end{gathered}
\]

It is natural to ask which Fano manifolds have \ft{} or \fgg{}
tangent bundles. For example, the Euler sequence shows that the
tangent bundle of a projective space is \ft{} for any \(t\).
On the other hand, let \(X\) be the flag variety of points and
lines in \(\PP^2\). Then \(T_X\) is globally generated. We will
see that the restriction of \(T_X\) to a suitable ruled surface
is not \ft{} for any \(t\) (see Section~\ref{example}). Thus the
two questions already have different answers for homogeneous
spaces of dimension three.

\subsection*{Main results}
In this paper we give the following characterizations of products
of projective spaces and rational homogeneous spaces.

\begin{theorem}\label{prod}
Let \(X\) be a complex Fano manifold. Then the following conditions
are equivalent.
\begin{enumerate}
\item \(T_X\) is \ft{} for some positive integer \(t\).
\item \(X\simeq\PP^{n_1}\times\cdots\times\PP^{n_{\rho(X)}}\)
for some positive integers \(n_1,\ldots,n_{\rho(X)}\).
\item \(T_X\) is \ft{} for any positive integer \(t\).
\end{enumerate}
In particular, if \(\rho(X)=1\) and \(T_X\) is \ft, then
\(X\simeq\PP^{\dim X}\).
\end{theorem}

In positive characteristic, Kanemitsu and Watanabe
\cite[Proposition 7.6]{KW} proved that a smooth Fano variety with
nef tangent bundle admitting a lifting of Frobenius modulo \(p^2\)
is a product of projective spaces. In Theorem~\ref{prod} we only
consider the cohomology of the Frobenius pullbacks on general
reductions of \(X\).

\begin{theorem}\label{hom}
Let \(X\) be a complex Fano manifold. Then the following conditions
are equivalent.
\begin{enumerate}
\item \(T_X\) is \fg.
\item \(T_X\) is globally generated.
\item \(X\) is a rational homogeneous space.
\end{enumerate}
\end{theorem}

By the Cartier operator we obtain that any \fgg{} locally free
sheaf on a smooth projective variety is \(F^u\GG\)-semipositive
for \(1\leq u\leq t\) (Proposition~\ref{drop}). Hence we have the
following consequence of Theorem~\ref{hom}.

\begin{cor}\label{iter}
Let \(X\) be a complex Fano manifold and \(t\) a positive integer.
Then \(T_X\) is \fgg{} if and only if \(X\) is a rational homogeneous
space.
\end{cor}

\subsection*{Strategies of the proofs}
Let \(h:\PP^1\to X\) be the normalization of a general member of a
minimal family of rational curves. Since \(T_X\) is nef in both
theorems, we have
\[
       h^*T_X\simeq\OO_{\PP^1}(2)\oplus
       \OO_{\PP^1}(1)^{\oplus d}\oplus
       \OO_{\PP^1}^{\oplus(\dim X-d-1)}.
\]
Fix a general point \(x\in X\) and a point \(z\in\PP^1\) such that
\(h(z)=x\). Consider the subspace of \(T_{X,x}\) given by the
positive part of \(h^*T_X\) at \(z\). We study the variation of
this subspace when the rational curve varies with \(x\) fixed.

For the proof of Theorem~\ref{prod}, we show that this subspace is
independent of the general member through \(x\). The following
result will be used twice, first for the family of rational curves
through \(x\), and then for the elementary contractions of \(X\).

\begin{theorem}\label{ruled}
Let \(\pi:S\to B\) be a \(\PP^1\)-bundle over a complex smooth
projective curve. Let
\begin{equation}\label{eq:kernel}
             0\longrightarrow K\longrightarrow E
               \longrightarrow\pi^*Q\longrightarrow0
\end{equation}
be an exact sequence of locally free sheaves on \(S\), where \(Q\)
is locally free on \(B\). Assume that \(E\) is \ft{} and that \(K\)
is ample on a general fiber of \(\pi\). Then \(K\) is nef.
\end{theorem}

For the proof of Theorem~\ref{hom}, we have to consider also the
case that the above subspace varies with the rational curve. It
turns out that in this case the variation of the subspace gives
a restriction on the global sections of the Frobenius pullback
of \(T_X\). More precisely, we obtain the following result.

\begin{theorem}\label{mult}
Let \(X\) be a complex Fano manifold with nef tangent bundle.
Assume that \(X\) is not isomorphic to \(Y\times\PP^r\) for any
\(Y\) and any \(r>0\). Let \(A\) be a very ample line bundle on
\(X\). Then for a general reduction modulo \(p=p_s\) the natural map
\begin{equation}\label{eq:mult}
 \begin{aligned}
 H^0(X_s,T_{X_s})^{(p)}\otimes H^0(X_s,A_s)
     &\longrightarrow H^0(X_s,F_s^*T_{X_s}\otimes A_s),\\
 v^{(p)}\otimes b&\longmapsto F_s^*v\otimes b
 \end{aligned}
\end{equation}
is an isomorphism.
\end{theorem}

Here \(V^{(p)}\) denotes the extension of scalars of a vector space
\(V\) by the Frobenius of the ground field, so \(v\mapsto v^{(p)}\)
is \(p\)-semilinear. The assumption on the factors of \(X\) is necessary. For
example, if \(X=\PP^1\) and \(A=\OO_{\PP^1}(1)\), the dimensions
of the two vector spaces in \eqref{eq:mult} are \(6\) and \(2p+2\),
respectively.

We briefly explain the relation between Theorems~\ref{ruled}
and~\ref{mult}. The restriction of the \(t\)-th Frobenius morphism
to the subscheme defined by the \(m\)-th power of an ideal
\(\mathcal I\) factors through the subscheme defined by \(\mathcal I\)
if \(m\le p^t\). In the proof of Theorem~\ref{ruled} we apply this
fact to the ideal of a section of a ruled surface and estimate the
first cohomology on its infinitesimal neighborhoods. In the proof
of Theorem~\ref{mult} we apply it to the ideal of a point and to
the ideal of the diagonal. This gives differential equations of
bounded order for the local components of the sections in
\eqref{eq:mult}. By the involutivity theorem of Gabber and the
geometry of chains of rational curves, we determine the solutions
of these equations.

\subsection*{Organization of the paper}
In Section~\ref{prelim} we recall the definitions and study the
dependence of \(F^t\GG\)-semipositivity on \(t\). In
Section~\ref{geom} we give some results on minimal rational curves
and projective space fibrations. We prove Theorems~\ref{ruled}
and~\ref{prod} in Section~\ref{surface}. In Section~\ref{equations}
we construct the differential equations. Theorems~\ref{mult}
and~\ref{hom} are proved in Section~\ref{charsec}. In
Section~\ref{example} we consider the flag variety mentioned above.

\subsection*{Notation}
We work over \(\CC\) unless otherwise stated. A Fano manifold is a
connected smooth projective variety \(X\) of positive dimension
with \(-K_X\) ample. We denote by \(\rho(X)\) the Picard number of
\(X\) and by \(T_{X,x}\) the tangent space of \(X\) at \(x\).
If \(E\) is locally free on \(X\), we write
\(\PP_X(E)=\Proj_X(\Sym E)\) for the projective bundle of
one-dimensional quotients of \(E\). We use
\(\plin(V)=\PP(V^\vee)\) for the space of lines in a vector
space \(V\). For a locally free sheaf \(E\) on a smooth projective
curve, \(\deg E\) denotes \(\deg\det E\).

\subsection*{Acknowledgments}
The first author was supported by National Natural Science Foundation of China (Grant No.
12501057, 12471040). The second author was supported by National Natural Science Foundation of China (Grant No.
12371047, 11771294) and Natural Science Foundation of Shanghai
(Grant No. 23ZR1447000).

\medskip
\noindent\textbf{AI declaration.}
The authors proposed the research questions and ideas of this paper. This work was partially assisted by AI. AI tools also assisted with English editing and checking the exposition. The authors are responsible for the final mathematical content.

\section{\texorpdfstring{\(F^t\)-semipositivity and \(F^t\GG\)-semipositivity}{F\string^t-semipositivity and F\string^tGG-semipositivity}}\label{prelim}

\subsection{Definitions and basic properties}
We use the notation of \cite[\S\S 2, 3]{Sun}. Let \(X\) be a
smooth projective variety, \(\OO_X(1)\) a very ample line bundle
and \(E\) a locally free sheaf on \(X\). Choose a thickening
\[
       (\widetilde X,\OO_{\widetilde X}(1),\widetilde E)
                           \longrightarrow\Spec R
\]
of \((X,\OO_X(1),E)\), where \(R\subset\CC\) is a finitely
generated \(\ZZ\)-algebra. After shrinking \(\Spec R\), we may
assume that \(\widetilde X\) is smooth and projective over
\(\Spec R\), \(\OO_{\widetilde X}(1)\) is relatively very ample
and \(\widetilde E\) is locally free. For a closed point \(s\)
of \(\Spec R\), let \(p_s\) be the characteristic of its residue
field and \(X_s\) the geometric fiber at \(s\). We denote by
\(F_s:X_s\to X_s\) the absolute Frobenius morphism and put
\[
                  q=p_s^t,\qquad E_s^{(q)}=(F_s^t)^*E_s .
\]
We write \(E_s^{(q)}(m)=E_s^{(q)}\otimes\OO_{X_s}(m)\).
We say that a property holds for almost all \(s\) if it holds for
all closed points of a nonempty open subset of \(\Spec R\).

\begin{defn}[{\cite[Definitions 3.5 and 3.8]{Sun}}]\label{defs}
Let \(t\) be a fixed positive integer.
\begin{enumerate}
\item We say that \(E\) is \ft{} if for any thickening as above
there exists an integer \(m_0\) such that
\[
               H^i(X_s,E_s^{(q)}(m_0-i))=0
\]
for any \(i>0\) and almost all \(s\). In other words, the
Castelnuovo--Mumford regularities of \(E_s^{(q)}\) are bounded
from above for almost all \(s\).
\item We say that \(E\) is \fgg{} if for any such thickening there
exists an integer \(m\) such that \(E_s^{(q)}(m)\) is globally
generated on \(X_s\) for almost all \(s\).
\end{enumerate}
\end{defn}

Here the integers \(m_0\) and \(m\) are independent of \(s\).
In (2) we require global generation at every point of \(X_s\).
For weak \(F^t\GG\)-semipositivity one only requires the evaluation
by global sections to be surjective on the reductions of a dense
open subset of \(X\).

In the following we will choose a common thickening of finitely
many varieties, morphisms and sheaves whenever necessary. This is
possible by \cite[Lemma 2.1]{Sun}. The image of a nonempty open
subset of a dominating refinement contains a nonempty open subset
of the original base. Since cohomology and global generation can be
checked after extending the residue field and absolute Frobenius
commutes with pullback, it suffices to verify the conditions after
such a refinement. We may also assume \(p_s\) to be larger than
any given constant by shrinking the base.

\begin{lem}\label{lem:reg}
Let \(E\) be a locally free sheaf on \(X\).
\begin{enumerate}
\item If \(E\) is \ft, then \(E\) is \fgg. If \(E\) is \fgg,
then \(E\) is nef.
\item Both properties in Definition~\ref{defs} are independent of
the choice of \(\OO_X(1)\) and are preserved by pullbacks under
morphisms of smooth projective varieties and by direct summands.
\end{enumerate}
\end{lem}

\begin{proof}
The first assertion follows from the Castelnuovo--Mumford lemma.
The second one was proved in \cite[section 3]{Sun}, but we still include the proof for the reader's convenience. Let \(v:C\to X\) be a morphism from a smooth
projective curve and \(v^*E\twoheadrightarrow L\) a quotient line
bundle. Choose a thickening of these data. By Definition~\ref{defs},
\(L_s^{\otimes q}\otimes v_s^*\OO_{X_s}(m)\) is globally generated
for almost all \(s\). Hence
\[
                   q\deg L+m\deg v^*\OO_X(1)\geq0 .
\]
Letting \(p_s\) tend to infinity, we obtain \(\deg L\geq0\).

For (2), let \(v:Y\to X\) be a morphism and \(\OO_Y(1)\) a
very ample line bundle. We recall the argument for pullbacks of
\ft{} locally free sheaves (see \cite[Proposition 3.17]{Sun}).
Put \(d=\dim Y\) and assume \(d>0\). Take \(m_0\) as in
Definition~\ref{defs}(1) and choose \(c\geq1\) such that
\(\reg\OO_{X_s}\leq c\) for almost all \(s\). By
\cite[Lemma 3.3]{Sun} we have an exact sequence
\[
    P_{d-1,s}\longrightarrow\cdots\longrightarrow P_{0,s}
                      \longrightarrow E_s^{(q)}\longrightarrow0,
    \qquad P_{j,s}=\OO_{X_s}(-m_0-jc)^{\oplus b_{j,s}} .
\]
Since the successive kernels are locally free, this sequence remains
exact after pulling back by \(v_s\). By Serre vanishing and
semicontinuity we can choose an integer \(a\) such that
\[
 H^{i+j}\bigl(Y_s,v_s^*\OO_{X_s}(-m_0-jc)\otimes
                         \OO_{Y_s}(a-i)\bigr)=0
\]
for \(1\le i\le d\), \(0\le j<d\) and almost all \(s\). Applying
the long exact sequences of cohomology successively, we obtain
\(H^i(Y_s,(v_s^*E_s)^{(q)}(a-i))=0\) for \(i>0\). Here we use
that \(i+d>d\) and that the integers \(b_{j,s}\) do not affect
the vanishing. The case \(d=0\) is clear.

For \(F^t\GG\)-semipositivity, take \(a\)
sufficiently large such that \(\OO_Y(a)\otimes v^*\OO_X(-m)\)
is globally generated. Then
\[
  (v_s^*E_s)^{(q)}(a)
    =v_s^*(E_s^{(q)}(m))\otimes
               \bigl(\OO_{Y_s}(a)\otimes v_s^*\OO_{X_s}(-m)\bigr)
\]
is globally generated for almost all \(s\). Taking \(v\) to be
the identity, we obtain the independence of the polarization.
Both conditions pass to direct summands by additivity.
\end{proof}

\subsection{The dependence on the integer \texorpdfstring{\(t\)}{t}}
We will use the following observation to reduce the study of
\(F^t\GG\)-semipositive tangent bundles to the case \(t=1\).

\begin{prop}\label{drop}
Let \(X\) be a smooth projective variety and \(E\) a locally free
sheaf on \(X\). If \(E\) is \fgg, then \(E\) is
\(F^u\GG\)-semipositive for any positive integer \(u\leq t\).
\end{prop}

\begin{proof}
It suffices to prove the assertion for \(u=t-1\) and \(t\geq2\).
Let \(n=\dim X\). Fix a thickening as in Definition~\ref{defs}
and put \(p=p_s\), \(G_s=(F_s^{t-1})^*E_s\). By assumption, there
is an integer \(m\) such that for almost all \(s\) we have a
surjection
\begin{equation}\label{eq:fsurj}
              \OO_{X_s}^{\oplus N_s}\longrightarrow
                    (F_s^*G_s)(m)\longrightarrow0 .
\end{equation}
Let \(b=n+1\). We claim that \(F_{s,*}(\omega_{X_s}(bp-m))\)
is globally generated for almost all \(s\). In fact, for
\(1\leq i\leq n\) we have
\[
 \begin{split}
 H^i\bigl(X_s,(F_{s,*}(\omega_{X_s}(bp-m)))(-i)\bigr)
      &= H^i\bigl(X_s,\omega_{X_s}((b-i)p-m)\bigr)\\
      &=0
 \end{split}
\]
for almost all \(s\). The first equality follows from the projection
formula and the finiteness of \(F_s\). For the second one, observe
that the regularities of \(\omega_{X_s}\) are bounded from above
by semicontinuity and \(b-i\geq1\). The claim follows from the
Castelnuovo--Mumford lemma.

Tensoring \eqref{eq:fsurj} with \(\omega_{X_s}(bp-m)\) and
applying \(F_{s,*}\), we obtain a surjection
\[
    \bigl(F_{s,*}(\omega_{X_s}(bp-m))\bigr)^{\oplus N_s}
        \longrightarrow G_s(b)\otimes F_{s,*}\omega_{X_s}
        \longrightarrow0.
\]
By the Cartier isomorphism in degree \(n\) we have a surjective
homomorphism \(F_{s,*}\omega_{X_s}\to\omega_{X_s}\)
\cite[\S 1.3]{BK}. Thus \(G_s(b)\otimes\omega_{X_s}\) is
globally generated. Choose an integer \(c\) such that
\(\omega_X^{-1}(c)\) is globally generated. It follows that
\(G_s(b+c)\) is globally generated for almost all \(s\). Since
\(b+c\) is independent of \(s\), this proves the proposition.
\end{proof}

\subsection{Infinitesimal neighborhoods}
The following elementary fact will be used in both proofs.
Let \(V\) be a scheme in characteristic \(p>0\), \(D\subset V\)
a closed subscheme with ideal sheaf \(\mathcal I\), and \(D_m\)
the subscheme defined by \(\mathcal I^m\).

\begin{lem}\label{thick}
If \(1\le m\le q=p^t\), the restriction of \(F_V^t\) to \(D_m\)
factors as
\[
             D_m\xrightarrow{\nu}D\lhook\joinrel\longrightarrow V,
             \qquad \nu|_D=F_D^t .
\]
In particular, any quotient \(E|_D\twoheadrightarrow P\) gives
a quotient \(((F_V^t)^*E)|_{D_m}\twoheadrightarrow\nu^*P\).
\end{lem}

\begin{proof}
For any local section \(a\) of \(\mathcal I\) one has
\(a^q\in\mathcal I^q\subseteq\mathcal I^m\). The assertions
follow by the definition of the Frobenius morphism.
\end{proof}

\section{Minimal rational curves and elementary contractions}\label{geom}

In this section, let \(X\) be a Fano manifold of dimension \(n\)
with nef tangent bundle. We first recall some properties of the
minimal rational curves on \(X\). Both proofs will make use of the
following description of the positive part of \(T_X\) on such a
curve.

\subsection{Minimal rational curves}\label{families}
By \cite{DPS,SW} (see also \cite[Corollary 3.2, Theorem 3.3 and
Proposition 3.7]{MOSWW}), the Mori cone of \(X\) is simplicial.
Any contraction \(f:X\to Y\) of a face of this cone is smooth
with connected fibers. Moreover, \(Y\) and the fibers of \(f\)
are Fano manifolds with nef tangent bundles if they have positive
dimension, and for any \(y\in Y\) we have
\[
                         \rho(f^{-1}(y))=\rho(X)-\rho(Y).
\]
We also use the fact that a complex Fano manifold is rationally
connected and simply connected \cite{Cam,KMM}.

Let \(R_1,\ldots,R_\rho\) be the extremal rays, where \(\rho=\rho(X)\).
Let \(f_i:X\to Y_i\) be the contraction of \(R_i\), and \(g_i:X\to Z_i\)
the contraction of the face generated by the rays \(R_j\) with \(j\ne i\).
In particular, \(\rho(Z_i)=1\). When \(\rho=1\), \(Y_i\) is a point
and \(g_i\) is the identity. Since no curve is contracted by both
\(f_i\) and \(g_i\), the morphism
\[
                      (f_i,g_i):X\longrightarrow Y_i\times Z_i
\]
is finite onto its image. Thus the homomorphism
\begin{equation}\label{eq:inj}
                 dg_i:K_i:=T_{X/Y_i}\longrightarrow g_i^*T_{Z_i}
\end{equation}
is injective at a general point of \(X\).

For each \(i\), take an irreducible family \(M_i\) of rational
curves of minimal anticanonical degree among the rational curves
whose numerical classes belong to \(R_i\). This family is unsplit
by the minimality of the degree and the extremality of \(R_i\).
Since \(T_X\) is nef, all its members are free. Let
\[
                  M_i\xleftarrow{\ \pi_i\ } U_i
                       \xrightarrow{\ e_i\ }X
\]
be the universal family and the evaluation morphism. We use the
following facts (see \cite[Proposition 2.10, Theorem 2.13 and
Notation 3.8]{MOSWW}). To apply the results on minimal families
to \(R_i\), one may take the polarization
\(-K_X+Nf_i^*H_i\), where \(H_i\) is ample on \(Y_i\) and
\(N\gg0\).

\begin{enumerate}
\item \(M_i\) and \(U_i\) are smooth projective varieties, \(\pi_i\)
is a smooth \(\PP^1\)-fibration and \(e_i\) is smooth and surjective.
The fibers of \(e_i\) are connected by the Stein factorization
and the simply connectedness of \(X\).
\item Let \(d_i+2\) be the anticanonical degree of a member of
\(M_i\). For the normalization \(h:\PP^1\to X\) of a general
member we have
\begin{equation}\label{eq:split}
        h^*T_X\simeq\OO(2)\oplus\OO(1)^{\oplus d_i}
                             \oplus\OO^{\oplus(n-d_i-1)} .
\end{equation}
\item For a general point \(x\in X\), the fiber
\(H_{i,x}=e_i^{-1}(x)\) is smooth irreducible of dimension \(d_i\).
The tangent map \(\tau_{i,x}:H_{i,x}\to\plin(T_{X,x})\) is finite
and birational onto its image \(\VC_{i,x}\), called the variety
of minimal rational tangents of \(M_i\) at \(x\).
\end{enumerate}

For a nef locally free sheaf \(V\) on \(\PP^1\), the direct sum
of the positive degree summands in a splitting of \(V\) is independent
of the splitting. In fact, it is given by
\[
           V^+=\ker\bigl(V\longrightarrow
                   H^0(\PP^1,V^\vee)^\vee\otimes\OO_{\PP^1}\bigr).
\]
For a general \(u=(h,z)\in H_{i,x}\), put
\(W_{i,u}=((h^*T_X)^+)_z\). By cohomology and base change the
\(W_{i,u}\)'s give a locally free subsheaf \(W_i\) of \(e_i^*T_X\)
with locally free quotient over the inverse image of a dense open
subset of \(M_i\). Since \(f_i h\) is constant, the homomorphism
from \((h^*T_X)^+\) to \(h^*f_i^*T_{Y_i}\) is zero. Hence
\begin{equation}\label{eq:vertical}
                     W_i\subseteq e_i^*K_i .
\end{equation}
All the above bundles and homomorphisms on this open subset can
be defined on a common thickening. After shrinking the open
subset and the arithmetic base, the quotient of \(e_i^*T_X\)
by \(W_i\) still restricts to a trivial bundle on the corresponding
\(\pi_i\)-fibers, by its construction as a pullback from \(M_i\).

Let \(\widehat{\VC}_{i,x}\) be the affine cone over \(\VC_{i,x}\).
If \(0\ne\alpha\in dh_z(T_{\PP^1,z})\), then for a general
\(u=(h,z)\in H_{i,x}\) one has
\begin{equation}\label{eq:tangent}
                     T_{\widehat{\VC}_{i,x},\alpha}=W_{i,u}
\end{equation}
as subspaces of \(T_{X,x}\) \cite[Lemma 2]{Mok}. Indeed, the
infinitesimal deformations of \(h\) fixing \(h(z)\) are given by
the sections of \(h^*T_X(-z)\). By \eqref{eq:split}, their first
derivatives at \(z\) generate \(W_{i,u}\). Taking the quotient
by \(\CC\alpha\) gives the tangent space of \(\VC_{i,x}\) at
\([\alpha]\).

\subsection{The case of a linear variety of minimal rational tangents}
We first give a consequence of a theorem of Araujo. Here and in
the following, linearity is considered at a general point.

\begin{lem}\label{linear}
If \(\VC_{i,x}\) is a linear subspace, then every fiber of \(f_i\)
is isomorphic to \(\PP^{d_i+1}\). In particular, if \(\rho(X)=1\),
then \(X\) is a projective space.
\end{lem}

\begin{proof}
By \cite[Theorem 1.1]{Ara}, there exist a dense open subset
\(X^0\subset X\) and a \(\PP^{d_i+1}\)-bundle
\(\varphi:X^0\to T^0\) such that every member of \(M_i\) meeting
\(X^0\) is a line in a fiber of \(\varphi\). Since \(M_i\) is
covering, \(f_i^*H_i\) has degree zero on lines of the fibers of
\(\varphi\). Hence \(f_i|_{X^0}\) factors through \(\varphi\).

Let \(D\) be a general fiber of \(f_i\). Then \(D\cap X^0\) is
a union of complete fibers of \(\varphi\). If
\(\dim\varphi(D\cap X^0)>0\), take a hyperplane section of its
image passing through one point and avoiding another, in a
quasi-projective embedding. The closure of its pullback in \(D\)
is a nonzero effective divisor which does not meet a line of the
fiber over the second point. This is impossible since \(\rho(D)=1\).
Therefore \(D\cap X^0\) is a single fiber of \(\varphi\). Being
complete, it coincides with \(D\).

Put \(r=d_i+1\). In the smooth projective family \(f_i\) the
divisibility of the relative anticanonical class in integral
second cohomology is locally constant. On each fiber the first
Chern class identifies the Picard group with the integral second
cohomology by Kodaira vanishing. Thus each fiber has index
\(r+1\) and is isomorphic to \(\PP^r\) by the theorem of Kobayashi
and Ochiai \cite{KO}.
\end{proof}

\subsection{Projective space fibrations}
Let \(f:X\to Y\) be a smooth projective morphism of smooth
projective varieties whose fibers are isomorphic to \(\PP^r\),
\(r\geq1\). For any morphism \(u:\PP^1\to Y\) we have
\begin{equation}\label{eq:bundle}
 X_u=X\times_Y\PP^1\simeq\PP_{\PP^1}(V),\qquad
 V=\bigoplus_{j=0}^r\OO(a_j),\qquad a_0\le\cdots\le a_r ,
\end{equation}
since \(\Br(\PP^1)=0\) (see \cite[Proposition 2.5]{Wat}).
We denote by \(p_u:X_u\to\PP^1\) and \(v:X_u\to X\) the natural
projections.

\begin{lem}\label{splitcrit}
Under the above notation, assume that \(Y\) is rationally
connected. If \(a_0=\cdots=a_r\) in \eqref{eq:bundle} for any
\(u:\PP^1\to Y\), then \(X\simeq Y\times\PP^r\) over \(Y\).
\end{lem}

\begin{proof}
By assumption \(X_u\simeq\PP^1\times\PP^r\) over \(\PP^1\).
Let \(V_0=f_*\omega_{X/Y}^{-1}\). By cohomology and base change,
\(V_0\) is locally free and
\[
           u^*V_0\simeq H^0(\PP^r,\OO_{\PP^r}(r+1))
                                             \otimes\OO_{\PP^1}
\]
for any \(u\). By a result of Biswas and dos Santos
\cite[Proposition 1.2]{BdS}, \(V_0\) is trivial. Fix a
trivialization. The complete relative anticanonical linear system
gives a closed immersion
\[
             X\lhook\joinrel\longrightarrow \PP_Y(V_0)
                   \simeq Y\times\PP^N,\qquad N=\rk V_0-1 .
\]
On \(\PP^1\), the product structure of \(X_u\) gives another
trivialization of \(u^*V_0\), with respect to which all the fibers
are embedded by the same Veronese embedding. Since the two
trivializations differ by a constant matrix, the morphism
\(Y\to\Hilb(\PP^N)\) given by the embedded fibers is constant
along every rational curve. Hence it is constant by rational
connectedness. This implies the assertion.
\end{proof}

\begin{cor}\label{splitcomp}
With the notation of Subsection~\ref{families}, assume that
\(\VC_{i,x}\) is linear and \((f_i,g_i):X\to Y_i\times Z_i\) is
surjective. Then \(X\simeq Y_i\times\PP^{d_i+1}\) over \(Y_i\).
\end{cor}

\begin{proof}
Put \(r=d_i+1\). By Lemma~\ref{linear} and the finiteness of
\((f_i,g_i)\), we have \(\dim Z_i=r\). Take an ample divisor
\(H\) on \(Z_i\) and put \(D=g_i^*H\). Then \(D\) is nef,
\(D^{r+1}=0\) and \(D\) has positive degree on each line of an
\(f_i\)-fiber. For any \(u:\PP^1\to Y_i\), write \(X_u\) as in
\eqref{eq:bundle}. Put \(v^*D=b\xi+cF\), where \(\xi\) is the
tautological divisor and \(F\) a fiber of \(p_u\). Then \(b>0\).
Restricting \(v^*D\) to the sections corresponding to
\(V\twoheadrightarrow\OO(a_j)\), we get \(ba_j+c\geq0\) for all
\(j\). On the other hand,
\[
            0=(b\xi+cF)^{r+1}=b^r\sum_{j=0}^r(ba_j+c).
\]
Therefore \(a_0=\cdots=a_r\). Since \(Y_i\) is rationally
connected, the assertion follows from Lemma~\ref{splitcrit}.
\end{proof}

\section{\texorpdfstring{\(F^t\)-semipositivity and products of projective spaces}{F\string^t-semipositivity and products of projective spaces}}\label{surface}

In this section we prove Theorems~\ref{ruled} and~\ref{prod}.
We first estimate the first cohomology of the Frobenius pullbacks
of a locally free sheaf on a ruled surface. As an application,
we show that the varieties of minimal rational tangents of the
fibers of an elementary contraction are linear.

\subsection{Locally free sheaves on ruled surfaces}
Let \(\pi:S\to B\) be a \(\PP^1\)-bundle over a smooth projective
curve. Consider an exact sequence \eqref{eq:kernel}. In the
following proposition we do not assume that \(E\) is \ft.

\begin{prop}\label{prop:estimate}
With the notation as above, assume that \(K\) is ample on a general
fiber of \(\pi\). Let \(D=\sigma(B)\) be a section
and let \(K|_D\twoheadrightarrow P\) be a vector bundle quotient of
rank \(e>0\) and degree \(\delta\). Fix a very ample line bundle \(A\)
on \(S\). Choose a common thickening of the above data.
Then for almost all \(s\) and all \(1\le m\le q=p_s^t\) we have
\begin{equation}\label{eq:estimate}
\begin{split}
 h^1(S_s,E_s^{(q)}\otimes A_s)
 \ \ge\ &-mq\delta-em\bigl(A\cdot D+1-g(B)\bigr)\\
          &+e\binom m2 D^2-Cq ,
\end{split}
\end{equation}
where \(C\) is independent of \(s\) and \(m\).
\end{prop}

\begin{proof}
Put
\(K_{q,A}=K_s^{(q)}\otimes A_s\) and
\(E_{q,A}=E_s^{(q)}\otimes A_s\).
The pullback of \eqref{eq:kernel} by Frobenius, followed by tensoring
with \(A_s\), yields
\begin{equation}\label{eq:upper}
 h^1(S_s,K_{q,A})\le h^1(S_s,E_{q,A})
      +h^0(B_s,Q_s^{(q)}\otimes\pi_{s*}A_s).
\end{equation}
Here we have used the projection formula. The bundle \(\pi_*A\) commutes
with base change since \(A\) has positive degree on the fibers. Choose
a line bundle \(L\) of positive degree on \(B\) and an inclusion of
bundles \(Q\hookrightarrow L^{\oplus N}\) by taking \(L\) sufficiently
positive. It follows that the last term in \eqref{eq:upper} is at most
\[
             N h^0(B_s,L_s^{\otimes q}\otimes\pi_{s*}A_s)\le Cq .
\]
For example, embed \(\pi_*A\) into a fixed sum of positive line
bundles as well, and use the bound \(h^0(B_s,M)\le1+\deg M\) for a
line bundle of nonnegative degree. These degrees are independent of \(s\).

On a general ruling \(\ell\) of \(S_s\), the summands of \(K_s|_\ell\)
have degrees at least one. This persists on an open set of reductions
by semicontinuity of \(h^0(\ell,K_s^\vee|_\ell)\). Indeed, the vanishing
locus on the relative base curve is open, and its image in the
arithmetic base contains an open set. Thus on \(\ell\) each summand
of \(K_{q,A}^\vee\otimes\omega_{S_s}(mD_s)\) has degree at most
\[
                 -q-A_s\cdot\ell-2+m < 0 \qquad(1\le m\le q).
\]
Any global section therefore vanishes on a dense open subset.
Serre duality gives
\begin{equation}\label{eq:H2}
                  H^2(S_s,K_{q,A}(-mD_s))=0 .
\end{equation}

Let \(D_{s,m}\) be the closed subscheme cut out by
\(\mathcal I_{D_s}^{\,m}\). By Lemma~\ref{thick}, for \(1\leq m\leq q\) we have a factorization
\[
     F_{S_s}^{t}|_{D_{s,m}}:D_{s,m}\xrightarrow{\ \nu\ }
                    D_s\lhook\joinrel\longrightarrow S_s .
\]
In particular, \(\nu|_{D_s}=F_{D_s}^{t}\). Pulling back the given
quotient on \(D_s\) produces a quotient on the entire thickening,
\[
 K_{q,A}|_{D_{s,m}}\ \twoheadrightarrow\
       J_m:=\nu^*P_s\otimes A_s|_{D_{s,m}} .
\]
By \eqref{eq:H2}, restriction from \(S_s\) to \(D_{s,m}\) is
surjective on \(H^1\). Since the thickening has dimension one, the
displayed quotient is also surjective on \(H^1\). Consequently
\begin{equation}\label{eq:lower}
 h^1(S_s,K_{q,A})\ge h^1(D_{s,m},J_m)\ge-\chi(D_{s,m},J_m).
\end{equation}

The bundle \(J_m\) is locally free on \(D_{s,m}\). Its filtration
by powers of the ideal of \(D_s\) has graded pieces
\[
 P_s^{(q)}\otimes A_s|_{D_s}\otimes\OO_{D_s}(-jD_s),
                  \qquad 0\le j<m .
\]
The Riemann--Roch formula on \(D_s\simeq B_s\) gives
\begin{align*}
 \chi(D_{s,m},J_m)
   &=\sum_{j=0}^{m-1}
         \bigl(q\delta+e(A\cdot D-jD^2+1-g(B))\bigr)\\
   &=mq\delta+em(A\cdot D+1-g(B))-e\binom m2 D^2 .
\end{align*}
Combining this equality with \eqref{eq:upper} and \eqref{eq:lower}
proves \eqref{eq:estimate}.
\end{proof}

\begin{proof}[Proof of Theorem~\ref{ruled}]
Since \(E\) is \ft, we can take a very ample line bundle \(A\)
on \(S\) such that
\(H^1(S_s,E_s^{(q)}\otimes A_s)=0\) on general reductions.
For any quotient \(P\) as in Proposition~\ref{prop:estimate}, fix
\(m\), divide \eqref{eq:estimate} by \(q\), and let \(q\to\infty\).
Then
\[
                         -m\deg P\le C .
\]
The bound \(C\) was obtained before choosing \(m\). Letting \(m\)
increase proves \(\deg P\ge0\). Taking \(P=K|_D\) proves the
section inequality.

To test nefness, let \(w:C\to S\) be a morphism from a smooth
connected projective curve. If \(w\) maps into a fiber \(\ell\),
the map \(E|_\ell\to\OO_\ell^{\oplus\rk Q}\) factors through the
degree-zero summands of the nef bundle \(E|_\ell\). Its kernel is
therefore nef, including on special fibers. If \(u=\pi w\) is
nonconstant, form \(S_C=C\times_B S\) with projection \(v:S_C\to S\).
The bundle \(v^*E\) is \ft{} by Lemma~\ref{lem:reg}, and \(v^*K\)
is ample on a general fiber of \(S_C\to C\). Apply the preceding
argument to the section \((\mathrm{id}_C,w)\) and any line bundle
quotient of \(w^*K\). Its degree is nonnegative, proving nefness.
\end{proof}

\begin{rem}\label{rem:quadratic}
If \(\delta<0\), take \(m=\lfloor\varepsilon q\rfloor\) with
\(0<\varepsilon\le1\) in \eqref{eq:estimate}. For each fixed very
ample \(A\) this gives
\[
 h^1(S_s,E_s^{(q)}\otimes A_s)
 \ge \left(-\varepsilon\delta+\frac{e\varepsilon^2}{2}D^2\right)q^2
                   -O(q).
\]
The coefficient is positive for small \(\varepsilon>0\). This estimate will be used in Section~\ref{example}.
\end{rem}

\subsection{The case of Picard number one}
We use the notation of Section~\ref{geom}. On a complete curve
parametrizing members of a minimal family the splitting type may
change at some points. We first extend the positive part on a
general member across these points.

\begin{lem}\label{lem:positive}
Let \(\pi:S\to B\) be a \(\PP^1\)-bundle over a smooth connected
projective curve, and let \(E\) be a nef vector bundle on \(S\).
Then \(R=\pi_*(E^\vee)\) is locally free and the natural map
\(E\to\pi^*R^\vee\) is surjective. Its kernel \(K\) restricts on a
fiber \(\ell_b\) to \((E|_{\ell_b})^+\) whenever
\(h^0(\ell_b,E^\vee|_{\ell_b})\) takes its generic value.
\end{lem}

\begin{proof}
The sheaf \(R\) is torsion-free on the smooth curve \(B\). For any
\(b\in B\), push forward the sequence
\[
 0\longrightarrow E^\vee(-\ell_b)\longrightarrow E^\vee
        \longrightarrow E^\vee|_{\ell_b}\longrightarrow0 .
\]
The projection formula gives \(\pi_*(E^\vee(-\ell_b))=R(-b)\).
Hence the natural map
\[
            R\otimes\kappa(b)\longrightarrow
                     H^0(\ell_b,E^\vee|_{\ell_b})
\]
is injective. All summands of \(E^\vee|_{\ell_b}\) have nonpositive
degree, so evaluation at any point of \(\ell_b\) is injective on
this space of sections. The map \(\pi^*R\to E^\vee\) is thus a
subbundle inclusion everywhere. Dualizing gives the surjection.
At points where the dimension of the space of sections equals
\(\rk R\), the displayed injection is an isomorphism, yielding the
claimed description of \(K\).
\end{proof}

Let \(Z\) be a fiber of a smooth morphism \(f:X\to Y\). If \(T_X\)
is \ft, then so is \(T_X|_Z\). Since \(T_Z\) is a subsheaf of
\(T_X|_Z\), we cannot apply Lemma~\ref{lem:reg} directly to
\(T_Z\). For this reason we prove the following proposition.

\begin{prop}\label{prop:rankone}
Let \(Z\) be a smooth complex Fano manifold of dimension \(r\ge1\)
and Picard number one. Suppose that there is an exact sequence
\begin{equation}\label{eq:extension}
   0\longrightarrow T_Z\longrightarrow E
               \longrightarrow\OO_Z^{\oplus c}\longrightarrow0
\end{equation}
with \(E\) \ft{} and \(c\ge0\). Then \(Z\simeq\PP^r\).
\end{prop}

\begin{proof}
By Lemma~\ref{lem:reg}, \(E\) is nef. The bundle \(T_Z\) is nef as
well. Indeed, given a quotient \(v^*T_Z\twoheadrightarrow L\) of
rank one on a smooth projective curve \(v:C\to Z\), divide \(v^*E\)
by the kernel of this quotient. The resulting quotient of \(v^*E\)
is an extension of \(\OO_C^{\oplus c}\) by \(L\). Its degree is
\(\deg L\), which is therefore nonnegative.

Take \(X=Z\) in Subsection~\ref{families}. We write the universal family as
\[
                         M\xleftarrow{\pi_1}U\xrightarrow{e} Z .
\]
Let \(x\) be a general point of \(Z\) and \(H_x=e^{-1}(x)\).
For the normalization \(h:\PP^1\to Z\) of a general member of \(M\) we have the
splitting \eqref{eq:split}, where \(n=r\) and \(d=\dim H_x\).
Since \(H^1(\PP^1,h^*T_Z)=0\), the pullback of
\eqref{eq:extension} by \(h\) splits. In particular
\[
                    (h^*T_Z)^+=(h^*E)^+\subseteq h^*E .
\]
For a general \(b=(h,z)\in H_x\), the subspace
\(W_b=((h^*E)^+)_z\subseteq T_{Z,x}\subseteq E_x\) has
dimension \(d+1\) and contains \(dh_z(T_{\PP^1,z})\).

We claim that \(W_b\) is independent of the general point \(b\)
of \(H_x\). If \(d=0\), then \(H_x\) is a point and the assertion of
the proposition follows from Lemma~\ref{linear}. Assume \(d\geq1\). Take two general points \(b_1,b_2\)
of \(H_x\) and a smooth irreducible complete curve \(B\) in
\(H_x\) passing through \(b_1\) and \(b_2\). For \(d=1\) we
take \(B=H_x\), and for \(d>1\) such a curve exists by Bertini's
theorem. Denote by \(i:B\hookrightarrow U\) the inclusion.
Consider the Cartesian diagram
\begin{equation}\label{eq:family}
 \begin{CD}
       S=B\times_M U @>{j}>> U\\
       @V{\pi}VV         @VV{\pi_1}V\\
       B @>{\pi_1\circ i}>> M .
 \end{CD}
\end{equation}
The morphism \(\pi\) has a section \(\sigma(b)=(b,i(b))\). Hence
it is a \(\PP^1\)-bundle, since the section divisor has relative
degree one. Let \(g=e\circ j\). Then \(g\sigma(B)=\{x\}\).

Put \(R=\pi_*((g^*E)^\vee)\). Lemma~\ref{lem:positive} gives an exact sequence
\[
    0\longrightarrow K\longrightarrow g^*E
     \longrightarrow\pi^*(R^\vee)
     \longrightarrow0 .
\]
The bundle \(K\) is ample on a general ruling. Its fibers along
the marked section at \(b_1,b_2\) give \(W_{b_1},W_{b_2}\), since
the number of trivial summands at either point is the generic one.
By Lemma~\ref{lem:reg} and Theorem~\ref{ruled},
\[
         \deg\sigma^*K\ge0,\qquad
         \sigma^*K\ \subset\ E_x\otimes\OO_B .
\]
For the classifying map \(\varphi:B\to\Gr(d+1,E_x)\) to the
Grassmannian of subspaces, we have
\[
 \deg\varphi^*\OO_{\Gr}(1)=-\deg\sigma^*K\le0 .
\]
The Pl\"ucker line bundle is ample, so \(\varphi\) is constant.
Thus \(W_{b_1}=W_{b_2}\). We obtain a fixed subspace \(W_x\subset T_{Z,x}\)
of dimension \(d+1\) containing all general tangent directions.
Since \(\VC_x\subseteq\plin(W_x)\) and both have dimension \(d\),
we have
\begin{equation}\label{eq:linear}
                        \VC_x=\plin(W_x).
\end{equation}

Now the assertion follows from Lemma~\ref{linear}.
\end{proof}

\subsection{The splitting of an elementary contraction}
For the second application of Theorem~\ref{ruled}, we consider
a section of minimal degree in the projective bundle
\eqref{eq:bundle}.

\begin{prop}\label{prop:split}
Let \(f:X\to Y\) be a smooth surjective morphism of smooth connected
complex projective varieties, all of whose fibers are isomorphic to
\(\PP^r\), with \(r\ge1\). Suppose that \(T_X\) is \ft. Then
\(X\times_Y\PP^1\) is a trivial projective space bundle for every
morphism \(u:\PP^1\to Y\). If \(Y\) is rationally connected, then
\(X\simeq Y\times\PP^r\) over \(Y\).
\end{prop}

\begin{proof}
For \(u:\PP^1\to Y\) we use the notation of \eqref{eq:bundle}.
The projection onto the first two summands of \(V\) gives a ruled
surface
\[
        S=\PP_{\PP^1}\bigl(\OO(a_0)\oplus\OO(a_1)\bigr)
                    \ \subset\ X_u .
\]
Let \(\pi=p_u|_S\), \(g=v|_S\), and let \(\sigma:\PP^1\to S\)
be the section given by the quotient onto \(\OO(a_0)\).
Pulling back the tangent sequence of \(f\) gives
\begin{equation}\label{eq:relativeT}
  0\longrightarrow g^*T_{X/Y}\longrightarrow g^*T_X
         \longrightarrow\pi^*u^*T_Y\longrightarrow0 .
\end{equation}
On each ruling of \(S\), the first term is the tangent bundle of
\(\PP^r\) restricted to a line, hence isomorphic to
\(\OO(2)\oplus\OO(1)^{\oplus(r-1)}\). Theorem~\ref{ruled}
gives \(\deg\sigma^*g^*T_{X/Y}\ge0\).

Since \(v^*T_{X/Y}=T_{X_u/\PP^1}\), we can compute this degree from
the relative Euler sequence
\[
 0\longrightarrow\OO_{X_u}\longrightarrow
 p_u^*V^\vee\otimes\OO_{X_u}(1)\longrightarrow
 T_{X_u/\PP^1}\longrightarrow0 .
\]
The tautological bundle has degree \(a_0\) along the chosen section.
It follows that
\begin{equation}\label{eq:balance}
 0\ \le\ \deg\sigma^*g^*T_{X/Y}
       =(r+1)a_0-\sum_{i=0}^r a_i
       =\sum_{i=1}^r(a_0-a_i)\ \le\ 0 .
\end{equation}
All \(a_i\) are equal. This proves triviality over \(\PP^1\).

If \(Y\) is rationally connected, the second assertion follows
from Lemma~\ref{splitcrit}.
\end{proof}

\begin{proof}[Proof of Theorem~\ref{prod}]
Assume that \(T_X\) is \ft{} for some \(t\geq 1\). By Lemma~\ref{lem:reg}, the tangent bundle is nef.
If \(\rho(X)=1\), take \(E=T_X\) and \(c=0\) in
Proposition~\ref{prop:rankone}. This gives \(X\simeq\PP^{\dim X}\).

Suppose \(\rho(X)>1\) and let \(f:X\to Y\) be the contraction of
an extremal ray. By Section~\ref{geom}, \(f\) is smooth, \(Y\) and the fibers
\(Z=f^{-1}(y)\) are Fano manifolds with nef tangent bundles and
\(\rho(Z)=1\).
The normal sequence of \(Z\) has the form
\[
       0\longrightarrow T_Z\longrightarrow T_X|_Z
                    \longrightarrow T_{Y,y}\otimes\OO_Z\longrightarrow0 .
\]
Its middle term is \ft{} by Lemma~\ref{lem:reg}. Thus
Proposition~\ref{prop:rankone} gives \(Z\simeq\PP^r\) for every
\(y\), where \(r=\dim X-\dim Y\). The Fano manifold \(Y\) is
rationally connected by \cite{Cam,KMM}. Proposition~\ref{prop:split}
now gives \(X\simeq Y\times\PP^r\). Restricting the tangent bundle
to \(Y\times\{z\}\) gives \(T_Y\oplus\OO_Y^{\oplus r}\), so \(T_Y\)
is \ft. Induction on the Picard number proves \textup{(2)}.

To prove \textup{(2)} \(\Rightarrow\) \textup{(3)}, write
\(X=\prod_{j=1}^k\PP^{n_j}\), let \(H_j\) be the pullback of
\(\OO_{\PP^{n_j}}(1)\), and use the polarization
\(H=\bigotimes_j H_j\). Choose a thickening of the product and the Euler
sequences. For any \(q=p_s^t\) the sum of their Frobenius pullbacks
is the exact sequence
\begin{equation}\label{eq:Euler}
 0\longrightarrow\OO_{X_s}^{\oplus k}\longrightarrow
 \bigoplus_{j=1}^k (H_{j,s}^{\otimes q})^{\oplus(n_j+1)}
 \longrightarrow (T_{X_s})^{(q)}\longrightarrow0 .
\end{equation}
For every \(l\ge0\), the first two terms twisted by \(H_s^{\otimes l}\)
have vanishing higher cohomology by the K\"unneth formula. The last
term has the same vanishing. Taking \(l=\dim X-i\) for
\(1\le i\le\dim X\) gives the uniform bound
\[
                  \reg_{H_s}\bigl((T_{X_s})^{(q)}\bigr)\le\dim X.
\]
By the refinement argument of Section~\ref{prelim} the bound holds
for any thickening with the given polarization. This proves
\textup{(3)}. The implication \textup{(3)} \(\Rightarrow\)
\textup{(1)} is clear.
\end{proof}

\section{Global sections of the Frobenius pullbacks}\label{equations}

Let \(X\) be a complex Fano manifold with nef tangent bundle.
In this section we begin the proof of Theorem~\ref{mult}. We
use the notation of Section~\ref{geom}. In the proof of
Proposition~\ref{prop:rankone}, the positive part of the
restriction of the tangent bundle to a general minimal rational
curve through a fixed point was independent of the curve. For
a Fano manifold with nef tangent bundle the situation is quite
different when \(\VC_{i,x}\) is nonlinear.

\subsection{The intersection of the positive parts}
We will use two observations concerning the subspaces \(W_{i,u}\)
and \(dg_i(K_{i,x})\) defined in Section~\ref{geom}.

\begin{lem}\label{nonlin}
Let \(x\) be a general point of \(X\). If \(\VC_{i,x}\) is
nonlinear, then
\[
                   \bigcap_{u\in H_{i,x}^{\circ}} W_{i,u}=0
\]
for any dense open subset of the fiber on which the positive
subbundle is defined.
\end{lem}

\begin{proof}
Suppose that \(0\ne v\in\bigcap_{u\in H_{i,x}^\circ} W_{i,u}\).
By \eqref{eq:tangent}, \(v\) is tangent to
\(\widehat{\VC}_{i,x}\) at a general point. For every polynomial in its
reduced ideal, the directional derivative along \(v\) vanishes
generically on the cone, hence belongs to the same ideal. Taylor
expansion in characteristic zero gives translation invariance
along \(\CC v\). Thus \(\VC_{i,x}\) is a projective cone with vertex
\([v]\).

We show that the normalization of \(\VC_{i,x}\) is singular
over \([v]\). In its linear span, the affine chart
at the vertex is an affine cone with standard graded domain \(R\).
Its normalization \(\overline R\) is finite and nonnegatively graded
with \(\overline R_0=\CC\). Indeed the scaling action lifts, and
a homogeneous integral equation rules out negative degrees and
makes degree-zero elements algebraic over \(\CC\). At the
homogeneous maximal ideal \(\mathfrak m=\overline R_{>0}\),
the subspace \(R_1\) injects into \(\mathfrak m/\mathfrak m^2\).
For a nonlinear cone in its span, \(\dim R_1>\dim R\). The
normalization is therefore singular above the vertex, contradicting
smoothness of \(H_{i,x}\).
\end{proof}

If \(\VC_{i,x}\) is linear, the subspace \(W_{i,u}\) is
constant for general \(u\in H_{i,x}\) by \eqref{eq:tangent}.
In this case we let \(x\) vary in a fiber of \(g_i\) and consider
the image of \(K_{i,x}\) in the tangent space of \(Z_i\). To
simplify the notation, we omit the subscript \(i\) in the following
lemma.

\begin{lem}\label{inc}
Suppose \(I=(f,g)(X)\subsetneq Y\times Z\). For general \(z\in Z\)
one has
\begin{equation}\label{eq:inc}
               \bigcap_{x\in X_z^\circ} dg_x(K_x)=0
                    \quad\text{in }T_{Z,z},
         \qquad X_z=g^{-1}(z),
\end{equation}
where \(X_z^\circ\) is any dense open where \eqref{eq:inj} holds.
\end{lem}

\begin{proof}
We endow \(I\) with the reduced structure. The sets \(S_z=f(X_z)\) are
irreducible of dimension \(d=n-\dim Z<\dim Y\) by finiteness of
\((f,g)\). After restricting to a dense open \(Z^\circ\), the family
\(I\to Z\) is flat with integral geometric fibers. Here one uses
generic flatness, generic reducedness in characteristic zero and
the surjection from the geometrically integral general fiber of
\(g\). It therefore defines a morphism
\[
             \chi:Z^\circ\longrightarrow \Hilb(Y),\qquad
                        z\longmapsto [S_z].
\]

We claim that \(\chi\) is generically finite onto its image.
Otherwise, we can take an integral projective curve \(\Gamma\subset Z\)
along whose general points \(S_z\) is a fixed proper subset \(S\).
For all \(z\in\Gamma\), \(S_z\subset S\), since the pullback of
\(g\) to \(\Gamma\) is smooth and open, so the inverse image of
the dense open in question is dense. Choose \(y\in Y\setminus S\)
and \(z'\) with \(y\in S_{z'}\). A general complete intersection
\(L\subset Y\) of codimension \(d+1\) through \(y\) misses \(S\)
and meets \(S_{z'}\) in a finite nonempty set. One may cut
successively by very ample hypersurfaces through \(y\), whose only
common base point is \(y\).

Now \(f^{-1}(L)\) is pure of dimension \(\dim Z-1\), and its map
to \(Z\) has finite nonempty fiber at \(z'\), again by finiteness of
\((f,g)\). Its image contains a nonzero effective divisor disjoint
from \(\Gamma\). This is impossible since \(\rho(Z)=1\).

In characteristic zero \(d\chi_z\) is thus injective at a general
point, by taking the reduced image of \(\chi\). If \(v\) belongs
to the intersection in \eqref{eq:inc}, then
\((0,v)\in T_{I,(f(x),z)}\) for general \(x\in X_z\).
It follows that the embedded first order deformation
\[
     d\chi_z(v)\in
     \Hom_{\OO_{S_z}}(\mathcal I_{S_z}/\mathcal I_{S_z}^2,\OO_{S_z})
\]
vanishes at a general point of \(S_z\). In fact, differentiating
local defining equations of \(I\) in the direction \((0,v)\)
computes its values up to sign. The restrictions of those equations
generate the fiber ideal by flatness. As \(S_z\) is integral and the
target is \(\OO_{S_z}\), the homomorphism is zero everywhere.
Injectivity gives \(v=0\).
\end{proof}

\subsection{A vanishing lemma}
We denote by \(J^a_S B\) the sheaf of principal parts of order
\(a\) of a line bundle \(B\) on a smooth variety \(S\). Its fiber
at a closed point \(u\) is the space of sections of \(B\) on the
subscheme defined by \(\mathfrak m_u^{a+1}\). For a smooth morphism
\(S\to Z\) we use \(J^a_{S/Z}B\) for the relative sheaf of
principal parts.

The following lemma allows us to use the intersection of subspaces
on a variety in characteristic zero to obtain the vanishing of
certain sections in positive characteristic.

\begin{lem}\label{sep}
Let \(h:U\to Z\) be a smooth projective surjection of smooth
irreducible varieties with connected fibers, \(V\) a vector bundle
on \(Z\), and \(B\) a line bundle on \(U\). Let \(W\subset h^*V\)
be a subbundle on a dense open subset \(U^\circ\). Suppose that for
general \(z\) one has
\begin{equation}\label{eq:intersection}
       \bigcap_{u\in U_z\cap U^\circ}W_u=0\quad\text{in }V_z .
\end{equation}
Choose a thickening of the above data. Then for almost all \(s\), any section
\[
   \sigma\in H^0(U_s,B_s\otimes F_{U_s}^*h_s^*V_s)
\]
whose restriction to \(U^\circ_s\) takes values in
\(B_s\otimes F_{U_s}^*W_s\) is zero.
\end{lem}

\begin{proof}
Consider first a geometric generic fiber \(S=U_z\) in characteristic
zero. For a general point \(u\in S\), a fixed finite jet determines
each section of \(B|_S\). Indeed the kernels of the jet maps are a
decreasing sequence of subspaces of a finite-dimensional vector
space, and their intersection is zero by the Krull intersection
theorem. Consequently there is an integer \(b\), independent of
the reductions, such that
\begin{equation}\label{eq:bounded}
 H^0(S,B|_S)\longrightarrow (J^b_S(B|_S))_u
             \quad\text{is injective for general }u.
\end{equation}
In fact, after shrinking \(Z\), we may assume that \(h_*B\)
is locally free and its formation commutes with base change. Thus
\eqref{eq:bounded} can be checked by the rank of the homomorphism
\(h^*h_*B\to J^b_{U/Z}B\).
On the other hand, by \eqref{eq:intersection} we can choose
finitely many general points \(u_j\) in the fiber such that
\(\bigcap_j W_{u_j}=0\). The injectivity of
\(V_z\to\bigoplus_j V_z/W_{u_j}\) is open on the corresponding fiber
product. Since the geometric general fibers of \(h\) are irreducible,
we can impose both rank conditions simultaneously on this fiber
product. They hold on a nonempty open subset of the corresponding
fiber product over a general point of \(Z_s\) for almost all \(s\),
by constructibility and base change.

We now work on such a fiber in characteristic \(p=p_s>b\).
By Lemma~\ref{thick}, on the
\(b\)-th infinitesimal neighborhood of \(u\), the subspace
\(F^*W_s\) in the constant space \(V_z^{(p)}\) is constant, with
value \(W_u^{(p)}\). In a Grassmannian chart its entries are
\(p\)-th powers, which are constant modulo \(\mathfrak m_u^{b+1}\).
Thus the projection of \(\sigma|_S\) to \(V_z^{(p)}/W_u^{(p)}\)
has zero \(b\)-jet at \(u\). By \eqref{eq:bounded} this projection
vanishes on \(S\). Intersecting over the chosen points gives
\(\sigma|_S=0\). Vanishing on general fibers suffices.
\end{proof}

\begin{rem}\label{dichotomy}
Suppose that \(X\) has no projective space factor. For each \(i\)
we apply Lemma~\ref{sep} to one of the following morphisms.
\begin{enumerate}
\item If \(\VC_{i,x}\) is nonlinear, we take \(h=e_i\), \(V=T_X\)
and \(W=W_i\). Then \eqref{eq:intersection} follows from
Lemma~\ref{nonlin}.
\item If \(\VC_{i,x}\) is linear, then \((f_i,g_i)(X)\ne Y_i\times
Z_i\) by Corollary~\ref{splitcomp}. We take \(h=g_i e_i\),
\(V=T_{Z_i}\) and \(W=e_i^*(dg_i(K_i))\) on the open subset
where \eqref{eq:inj} has maximal rank. The morphism \(g_i e_i\)
is smooth and projective with connected fibers. Since \(e_i\)
is surjective, \eqref{eq:intersection} follows from Lemma~\ref{inc}.
\end{enumerate}
\end{rem}

\subsection{Differential operators associated to minimal rational curves}
Let \(A\) be a very ample line bundle on \(X\). Put \(L_i=e_i^*A\)
and let \(a_i\) be its degree on a fiber of \(\pi_i\). Notice
that the image of any \(b\in H^0(X,A)\) on such a fiber is a
global section of \(\OO_{\PP^1}(a_i)\). We use this observation
to construct a differential operator \(P_i\) of order
\(k_i=a_i+1\) on \(A\).

There is an exact sequence on \(U_i\)
\begin{equation}\label{eq:rel}
 0\longrightarrow \pi_i^*(\pi_{i*} L_i)
  \longrightarrow J^{k_i}_{U_i/M_i}L_i
  \xrightarrow{\ q_i\ } B_i\longrightarrow 0 .
\end{equation}
Here the first map evaluates relative jets of sections on the
fibers. Composing it with truncation to order \(a_i\) gives an
isomorphism, because an \(a_i\)-jet at a single point of \(\PP^1\)
determines a section of \(\OO(a_i)\) and the dimensions agree.
In particular \(B_i\) is a line bundle, canonically identified
with \(L_i\otimes(\Omega^1_{U_i/M_i})^{\otimes k_i}\) by the highest
jet term. These assertions hold in arbitrary characteristic.

Pullback of jets and restriction to the fibers followed by \(q_i\)
give a morphism
\begin{equation}\label{eq:jetmap}
     \alpha_i:e_i^* J_X^{k_i}A\longrightarrow B_i .
\end{equation}
For a local section \(b\) of \(A\), this takes its jet to
\(\delta_i b=q_i(j^{k_i}_{\pi_i}(e_i^*b))\).
In particular \(\delta_i b=0\) for every global section of \(A\).
At \(u\in U_i\) over \(x=e_i(u)\) the map on the highest term,
evaluated on \(\lambda^{k_i}\) for \(\lambda\in T_x^*X\), is,
up to the line bundle factor,
\begin{equation}\label{eq:symbol}
          \left(\lambda\circ de_{i,u}|_{T_{U_i/M_i,u}}\right)^{k_i}.
\end{equation}

For use on \(X\), choose a sufficiently positive very ample line
bundle \(N_i\) on \(U_i\) and finitely many generating sections
\(t_{i,1},\ldots,t_{i,m_i}\) of it. We can arrange that
\(e_{i*}(B_i\otimes N_i)\) is locally free and commutes with base
change by relative Serre vanishing and flatness. Multiplication of
\(\alpha_i\) by these sections and adjunction define a morphism
\[
     J_X^{k_i}A\longrightarrow E_i,\qquad
         E_i=\bigl(e_{i*}(B_i\otimes N_i)\bigr)^{\oplus m_i}.
\]
Write \(P_i:A\to E_i\) for the corresponding differential operator.
It satisfies \(P_i b=0\) on an open set if and only if
\(\delta_i b=0\) above that open set. Since the \(t_{i,j}\) have
no common zero, the order-\(k_i\) symbol of \(P_i\) vanishes at
\((x,\lambda)\) precisely when \eqref{eq:symbol} vanishes at
every \(u\in e_i^{-1}(x)\). All the morphisms in
\eqref{eq:rel}--\eqref{eq:jetmap} and the passage to \(P_i\)
are compatible with a general reduction modulo \(p\).

\begin{prop}\label{equationsmodp}
With the above notation, assume that \(X\) has no projective
space factor. For almost all \(s\), let
\[
                \sigma\in H^0(X_s,F_s^*T_{X_s}\otimes A_s).
\]
In every frame pulled back from a local frame of \(T_{X_s}\),
each component \(b\) of \(\sigma\) is a local section of \(A_s\)
satisfying \(P_{i,s}b=0\) for every \(i\).
\end{prop}

\begin{proof}
Take \(p=p_s>\max_i k_i\). A differential operator of order \(k_i<p\)
commutes with multiplication by a \(p\)-th power. Indeed, applying Lemma~\ref{thick} to the diagonal, we have
\[
              1\otimes c^p-c^p\otimes 1
                     =(1\otimes c-c\otimes 1)^p
                     \equiv 0\pmod{\mathcal I_\Delta^{k_i+1}} .
\]
Consequently, componentwise application of \(\delta_{i,s}\) gives
a well-defined global section
\[
        \delta_{i,s}\sigma\in H^0\bigl(U_{i,s},
             B_{i,s}\otimes F_{U_{i,s}}^* e_{i,s}^*T_{X_s}\bigr).
\]
Indeed, the transition matrices in a Frobenius frame have
\(p\)-th powers as entries. The same calculation for relative
jets applies to the Frobenius pullback of a homomorphism of
locally free sheaves on \(U_{i,s}\).

Let \(h:\PP^1\to X_s\) be the restriction of \(e_{i,s}\) to
a general fiber of \(\pi_{i,s}\).
On this curve the projection of \(h^*\sigma\) to the Frobenius
pullback of the trivial quotient in \eqref{eq:split}, tensored
with \(h^* A_s\), is a tuple of global sections of \(\OO(a_i)\).
It follows from \eqref{eq:rel} that \(q_{i,s}\) maps their
\(k_i\)-jets to zero.
Commutation with the Frobenius pullback of the quotient map gives
\begin{equation}\label{eq:positive}
           \delta_{i,s}\sigma\ \in\
                  B_{i,s}\otimes F_{U_{i,s}}^* W_{i,s}
           \quad\text{on the open where \(W_{i,s}\) is defined.}
\end{equation}
Indeed the image in the quotient bundle vanishes on general
fibers and hence vanishes identically on this open subset.

If \(\VC_{i,x}\) is nonlinear, applying Lemma~\ref{sep} to
\(e_i\) with \(B=B_i\) as in Remark~\ref{dichotomy}(1), we obtain
\(\delta_{i,s}\sigma=0\).
Assume now that \(\VC_{i,x}\) is linear. Consider the image of
\(\delta_{i,s}\sigma\) under the Frobenius pullback of the
reduction of \(e_i^*dg_i\). On the open
of full rank the result lies in the Frobenius pullback of
\(e_i^*(dg_i(K_i))\), tensored with \(B_i\), by
\eqref{eq:vertical} and \eqref{eq:positive}. By Lemma~\ref{sep}
and Remark~\ref{dichotomy}(2), this image is zero. By
\eqref{eq:inj} the map is generically injective on the Frobenius
pullback of \(e_i^*K_i\), so \(\delta_{i,s}\sigma=0\) in this case
as well. This is the assertion about the \(P_{i,s}\).
\end{proof}

\begin{rem}
In the proof of Proposition~\ref{equationsmodp} all the results
on minimal rational curves and the Hilbert scheme are used in
characteristic zero. We only need to consider the reductions of a
finite number of morphisms of varieties and locally free sheaves
together with the rank conditions in Lemma~\ref{sep}.
\end{rem}

\section{\texorpdfstring{\(F^1\GG\)-semipositivity and rational homogeneous spaces}{F\string^1GG-semipositivity and rational homogeneous spaces}}\label{charsec}

In this section we prove Theorems~\ref{mult} and~\ref{hom}. We
first study the differential equations constructed in the previous
section over \(\CC\). We will see that the characteristic variety
of the corresponding \(\DD_X\)-module is contained in the zero
section of the cotangent bundle of \(X\). For this purpose we need
the following result on chains of rational curves.

\subsection{Chains of minimal rational curves}
For \(1\leq i\leq\rho\), put \(D_i=U_i\times_{M_i}U_i\) and
let \(l_i,r_i:D_i\to X\) be the two evaluation morphisms.
For any sequence \(\mathbf i=(i_1,\ldots,i_m)\), consider
\[
       D_{\mathbf i}=D_{i_1}\times_X D_{i_2}
                        \times_X\cdots\times_X D_{i_m},
\]
where we take the fiber product with respect to \(r_{i_j}\)
and \(l_{i_{j+1}}\). We denote by \(l_{\mathbf i}\) and
\(r_{\mathbf i}\) the morphisms from \(D_{\mathbf i}\) to \(X\)
induced by \(l_{i_1}\) and \(r_{i_m}\), respectively. Thus the
two marked points on a member of \(M_i\) are allowed to coincide.

\begin{lem}\label{chains}
There exists a sequence \(\mathbf i\) such that for any point
\(x\in X\), \(l_{\mathbf i}^{-1}(x)\) is smooth irreducible and
\[
              r_{\mathbf i}|_{l_{\mathbf i}^{-1}(x)}:
                    l_{\mathbf i}^{-1}(x)\longrightarrow X
\]
is surjective and smooth at a general point.
\end{lem}

\begin{proof}
Since \(\pi_i\) and \(e_i\) are smooth projective morphisms with
connected fibers, the same holds for \(l_i\) and \(r_i\). It follows
by induction that \(l_{\mathbf i}\) and \(r_{\mathbf i}\) are smooth
projective morphisms with connected fibers. In particular the
variety \(D_{\mathbf i}\) and its image \(R_{\mathbf i}\) under
\((l_{\mathbf i},r_{\mathbf i})\) are irreducible.

Take \(\mathbf i\) such that \(\dim R_{\mathbf i}\) is maximal
and put \(R=R_{\mathbf i}\). For any other sequence \(\mathbf j\),
the image for the concatenation of \(\mathbf i\) and \(\mathbf j\)
contains \(R_{\mathbf i}\) and \(R_{\mathbf j}\), since each
\(R_{(i)}\) contains the diagonal. By maximality this image is
equal to \(R\). Thus \(R\) is the union of the images for all
sequences and is an equivalence relation on \(X\).

Suppose that a general equivalence class has dimension \(d<n\). Take two distinct
general classes \(B,C\) and \(c\in C\). Choose a general complete
intersection \(L\) of codimension \(d+1\) through \(c\), disjoint
from \(B\) and meeting \(C\) in finitely many points. The image
\[
                  \operatorname{pr}_2(R\cap(L\times X))
\]
is closed and disjoint from \(B\). It contains a divisor. Indeed
\(\dim R=n+d\), and cutting by \(d+1\) equations gives local
dimension at least \(n-1\) at \((c,c)\), where the second
projection has finite fiber. Such a divisor has degree zero on
each \(R_i\), since a member of each family through a point of
\(B\) lies in \(B\). This contradicts the fact that the rays span
the space of numerical curve classes and a nonzero effective
divisor has positive intersection with an ample complete
intersection curve. Hence \(R=X\times X\). The assertion follows from
generic smoothness applied to \(r_{\mathbf i}|_{l_{\mathbf i}^{-1}(x)}\).
\end{proof}

\subsection{The characteristic variety}
Let \(A\) be as in Theorem~\ref{mult}. We consider the differential
operators \(P_i:A\to E_i\) constructed in Section~\ref{equations}.
For locally free sheaves \(D,E\), denote by
\(\DD_X(D,E)\) the sheaf of algebraic differential operators from
\(D\) to \(E\), and put \(\DD_X=\DD_X(\OO_X,\OO_X)\).
Consider the coherent left \(\DD_X\)-module
\begin{equation}\label{eq:module}
    \MC=\DD_X(A,\OO_X)
       \bigg/ \sum_{i=1}^{\rho}\DD_X(E_i,\OO_X)\circ P_i .
\end{equation}
In local frames this is a cyclic module with a finite set of
relations given by the scalar components of the \(P_i\).
Let \(\Lambda=\Char(\MC)_{\mathrm{red}}\subset T^*X\).
Consider the quotient filtration on \(\MC\) induced by the order
filtration. In a local trivialization of \(A\), the associated
graded module is a quotient of \(\Sym T_X\) by an ideal containing
the principal symbols of all the scalar components of the \(P_i\)'s.
It follows from \eqref{eq:symbol} that any \((x,\lambda)\in\Lambda\)
satisfies
\begin{equation}\label{eq:ann}
   (de_{i,u}^*\lambda)|_{T_{U_i/M_i,u}}=0
          \qquad\text{for all \(i\) and all \(u\in e_i^{-1}(x)\).}
\end{equation}
If the tangent directions of all the chosen minimal curves through
\(x\) generate \(T_{X,x}\), then \(\lambda=0\) by \eqref{eq:ann}.
However, this need not be the case even if \(X\) is a rational
homogeneous space (see Section~\ref{example}). To overcome this
difficulty we make use of the involutivity of \(\Lambda\). Recall
that a reduced closed subset of a cotangent bundle is involutive
if the Poisson bracket of any two local sections of its ideal
sheaf belongs to the ideal sheaf.

\begin{lem}\label{transport}
Let \(e:U\to X\) be smooth and let \(\pi:U\to M\) be smooth with
connected fibers, all varieties smooth over \(\CC\). Suppose a
closed reduced involutive subset \(\Lambda\subset T^*X\) satisfies
\eqref{eq:ann} for \(e,\pi\). If \(u,v\) lie over the same point
\(m\in M\) and \((e(u),\lambda)\in\Lambda\), then there are
\(\eta\in T_m^*M\) and \((e(v),\lambda')\in\Lambda\) with
\begin{equation}\label{eq:transport}
              de_u^*\lambda=d\pi_u^*\eta,\qquad
              de_v^*\lambda'=d\pi_v^*\eta.
\end{equation}
If \(\lambda\ne 0\), then \(\lambda'\ne 0\).
\end{lem}

\begin{proof}
Inside \(T^*U\) form the closed reduced subset
\[
        \widetilde\Lambda
           =\{(w,de_w^*\mu)\mid(e(w),\mu)\in\Lambda\}.
\]
It is involutive. In local coordinates for the submersion \(e\),
it is the product of \(\Lambda\) with the zero section in the
extra cotangent variables. Its ideal is generated by equations of
\(\Lambda\) in the original variables and the extra momentum
coordinates. The mixed Poisson brackets of these generators vanish.
By \eqref{eq:ann}, \(\widetilde\Lambda\) is contained in the
subbundle \(\pi^*T^*M\) embedded by \(d\pi^*\).

Take local analytic coordinates \((t,z)\) for \(\pi\) with \(z\)
coordinates on \(M\), and dual coordinates \((\tau,\zeta)\).
Every \(\tau_j\) vanishes on \(\widetilde\Lambda\). Involutivity of
its reduced ideal implies stability of that ideal under
\(\{\tau_j,-\}=\pm\partial/\partial t_j\). Thus membership in
\(\widetilde\Lambda\) propagates locally with \(z,\zeta\) fixed
and \(\tau=0\). Explicitly, all derivatives in \(t\) of each
local defining function vanish at a point of the subset, so its
Taylor series vanishes along the local fiber. This reasoning also
applies at singular points, since the reduced ideal is involutive.

The first equality of \eqref{eq:transport} determines \(\eta\)
by \eqref{eq:ann}. The set of \(w\in\pi^{-1}(m)\) with
\((w,d\pi_w^*\eta)\in\widetilde\Lambda\) is open by the preceding
calculation and closed by construction. It contains \(u\), so it
contains \(v\). Both cotangent pullbacks are injective, giving
the last assertion.
\end{proof}

\begin{prop}\label{trivial}
For the system \eqref{eq:module}, evaluation on its global
solutions identifies
\[
         \MC\simeq \OO_X\otimes_\CC H^0(X,A)^\vee
\]
as a left \(\DD_X\)-module with the trivial connection on the right.
\end{prop}

\begin{proof}
By the involutivity theorem of Gabber \cite{Gab} (see also
\cite[Theorem 3.44]{Mustata}), \(\Lambda\) is involutive. Hence
we can apply Lemma~\ref{transport} to \(e_i\) and \(\pi_i\) for any
\(i\).
For a pair of marks \((u,v)\in U_i\times_{M_i}U_i\), the two
covectors in \eqref{eq:transport} satisfy
\begin{equation}\label{eq:two}
                \lambda(de_{i,u}\dot u)
                      =\lambda'(de_{i,v}\dot v)
\end{equation}
for every tangent vector \((\dot u,\dot v)\) to this fiber product,
because \(d\pi_{i,u}\dot u=d\pi_{i,v}\dot v\).

Assume that \((x,\lambda)\in\Lambda\) and \(\lambda\ne0\).
Take \(\mathbf i=(i_1,\ldots,i_m)\) as in Lemma~\ref{chains} and
a point \(w\in l_{\mathbf i}^{-1}(x)\) at which the differential
of \(r_{\mathbf i}|_{l_{\mathbf i}^{-1}(x)}\) is surjective.
Let \(x=x_0,x_1,\ldots,x_m\) be the successive marked images of
the chain corresponding to \(w\). By Lemma~\ref{transport} we
obtain \((x_j,\lambda_j)\in\Lambda\) with \(\lambda_j\ne0\)
for \(1\le j\le m\), starting with \(\lambda_0=\lambda\).
For any \(\dot w\in T_{l_{\mathbf i}^{-1}(x),w}\), let
\(\dot x_j\) denote the induced tangent vector at \(x_j\).
By \eqref{eq:two} we have
\[
 0=\lambda_0(\dot x_0)=\lambda_1(\dot x_1)=\cdots
      =\lambda_m(\dot x_m)
      =\lambda_m(dr_{\mathbf i,w}(\dot w)).
\]
By the choice of \(w\), this implies \(\lambda_m=0\), a
contradiction.

Thus \(\Lambda\) is contained in the zero section. For the induced
good filtration, a power of the ideal of the zero section kills
\(\operatorname{gr}\MC\) locally. It is therefore finite over
\(\OO_X\), and the filtration stabilizes locally, proving that
\(\MC\) is \(\OO_X\)-coherent. Such a left \(\DD_X\)-module in
characteristic zero is a locally free sheaf with an integrable
connection \cite[Propositions 3.10 and 3.18]{Mustata}. Since \(X\)
is simply connected, \(\MC^{\rm an}\) has a global frame of
horizontal sections. These sections are algebraic by GAGA.

Finally, \(\Hom_{\DD_X}(\MC,\OO_X)\) is the space of global
solutions of \(P_i b=0\) in \(A\). This follows in local frames by
sending an operator \(Q\) to \(Q(b)\), and the descriptions agree
on overlaps. All global sections of \(A\) solve the system by
\eqref{eq:rel}. Hence the evaluation homomorphism
\[
      \MC\longrightarrow H^0(X,A)^\vee\otimes_\CC\OO_X,\qquad
            [Q]\longmapsto\bigl(b\mapsto Q(b)\bigr)
\]
is an isomorphism, since the connection is trivial.
\end{proof}

\subsection{Reduction modulo \texorpdfstring{\(p\)}{p} of the differential equations}
The above argument is carried out in characteristic zero. To prove
Theorem~\ref{mult}, we will use only finitely many equalities of
differential operators obtained from Proposition~\ref{trivial}.

Choose a basis \(b_1,\ldots,b_N\) of \(H^0(X,A)\). On a finite
affine open cover trivializing the bundles in \eqref{eq:module},
lift the horizontal classes dual to the \(b_j\) to local operators
\(Q_j:A\to\OO_X\). We may refine the cover as needed. For each
member of the cover we have identities
\begin{align}
   Q_j(b_\ell)&=\delta_{j\ell},\label{eq:dual}\\
   \operatorname{id}_A-\sum_j b_j Q_j
        &=\sum_i R_i' P_i,\label{eq:resolution}\\
   \partial\circ Q_j&=\sum_i S_{ji\partial}P_i
       \quad\text{for each member \(\partial\) of a local frame of \(T_X\)} .
       \label{eq:horiz}
\end{align}
Here \(R_i':E_i\to A\) and \(S_{ji\partial}:E_i\to\OO_X\) are
differential operators. For \eqref{eq:resolution}, trivialize
\(A\). The left side evaluates to zero on all the \(b_\ell\)
by \eqref{eq:dual}. Its class in \(\MC\) therefore vanishes by
Proposition~\ref{trivial}. Formula \eqref{eq:horiz} follows from
horizontality. Membership in the submodule in \eqref{eq:module}
gives the stated presentations locally. Only finitely many such
presentations are needed by quasi-compactness.

All these identities can be written as equalities of maps from
principal parts of some common finite order, taking account of
the orders of the compositions. They persist on general reductions,
where we may take \(p\) larger than that order. The \(b_{j,s}\)
still form a basis of \(H^0(X_s,A_s)\) by cohomology and base
change. We may therefore apply \eqref{eq:dual}--\eqref{eq:horiz} to
local sections on \(X_s\) for almost all \(s\).

\begin{lem}\label{local}
For almost all \(s\), on each of the above open subsets of \(X_s\),
any local section
\(b\) of \(A_s\) solving every \(P_{i,s}b=0\) admits a unique
expression
\begin{equation}\label{eq:local}
                      b=\sum_{j=1}^N c_j^p b_{j,s}
\end{equation}
with regular functions \(c_j\). The expressions agree upon
restriction to smaller opens.
\end{lem}

\begin{proof}
Put \(f_j=Q_{j,s}(b)\). By \eqref{eq:resolution} and
\eqref{eq:horiz} we have
\[
                         b=\sum_j f_j b_{j,s},\qquad df_j=0 .
\]
On a smooth variety over a
perfect field the kernel of the differential on functions is the
subsheaf of \(p\)-th powers. For example, at the function field
this follows by using a separating transcendence basis as a
\(p\)-basis. A rational \(p\)-th root of a regular function is
regular by normality. Thus \(f_j=c_j^p\). Conversely, applying
\(Q_{j,s}\) to any expression \eqref{eq:local} recovers \(c_j^p\)
by \eqref{eq:dual} and the order bound. Reducedness gives
uniqueness of the roots, and therefore compatibility on overlaps.
\end{proof}

\begin{proof}[Proof of Theorem~\ref{mult}]
Let \(\sigma\) be a global section of \(F_s^*T_{X_s}\otimes A_s\), where \(s\)
is general.
In a local frame \(v_1,\ldots,v_n\) of \(T_{X_s}\) write
\(\sigma=\sum_{\ell} F_s^*v_\ell\otimes a_\ell\).
By Proposition~\ref{equationsmodp} and Lemma~\ref{local} we have
\[
       a_\ell=\sum_j c_{\ell j}^{\,p} b_{j,s},
       \qquad
       \sigma=\sum_j F_s^*\!\left(\sum_\ell c_{\ell j}v_\ell\right)
                                          \otimes b_{j,s}.
\]
If the tangent frame changes by a matrix \(G\), the Frobenius
frame changes by the entrywise \(p\)-th power of \(G\).
Uniqueness in \eqref{eq:local} implies that the columns
\((c_{\ell j})_\ell\) transform by \(G^{-1}\) in the new frame.
Thus for each \(j\) the local vector fields glue to a global
\(w_j\in H^0(X_s,T_{X_s})\). This proves surjectivity of
\eqref{eq:mult}. The same uniqueness gives injectivity, since
over the perfect residue field a tensor in the source can be
written uniquely as \(\sum_j w_j^{(p)}\otimes b_{j,s}\).
\end{proof}

\subsection{Proofs of Theorem~\ref{hom} and Corollary~\ref{iter}}

\begin{proof}[Proof of Theorem~\ref{hom}]
We first prove \textup{(1)} \(\Rightarrow\) \textup{(2)}. By
Lemma~\ref{lem:reg}, \(T_X\) is nef. If \(X=\PP^r\times X'\),
then \(X'\) is a point or a Fano manifold. Taking the restriction
of \(T_X\) to \(\{z\}\times X'\) for a point \(z\in\PP^r\), we
see that \(T_{X'}\) is a direct summand of the restriction, hence
is \fg. Since \(T_{\PP^r}\) is globally generated, by induction
on the dimension we may assume that \(X\) has no projective space
factor.

Take a thickening of \(X\) and a very ample line bundle \(A\)
such that \(F_s^*T_{X_s}\otimes A_s\) is globally generated for
almost all \(s\). This is possible by Definition~\ref{defs}(2)
after increasing the twist. For each \(x\in X_s\) let
\[
          V_x=\im\bigl(H^0(X_s,T_{X_s})\to T_{X_s,x}\bigr).
\]
Since \(A_s\) is globally generated, it follows from
Theorem~\ref{mult} that
\[
 \begin{split}
    V_x^{(p)}\otimes A_s|_x
       &=\im\bigl(H^0(X_s,F_s^*T_{X_s}\otimes A_s)
                  \to (F_s^*T_{X_s}\otimes A_s)|_x\bigr)\\
       &=(F_s^*T_{X_s}\otimes A_s)|_x.
 \end{split}
\]
Hence \(V_x=T_{X_s,x}\) for any \(x\in X_s\) and almost all \(s\).
Let \(\varphi:\widetilde X\to\Spec R\) denote the morphism of the
thickening. After shrinking \(\Spec R\), the formation of
\(\varphi_*T_{\widetilde X/R}\) commutes with base change.
The image under \(\varphi\) of the support of the cokernel of
\[
              \varphi^*\varphi_*T_{\widetilde X/R}
                          \longrightarrow T_{\widetilde X/R}
\]
is closed and contains no general closed point. Thus \(T_X\)
is globally generated.

For \textup{(2)} \(\Rightarrow\) \textup{(3)}, let \(G=\Aut^0(X)\).
Since \({\rm Lie}(G)=H^0(X,T_X)\), the differential of each
orbit map is surjective at the identity. Thus every orbit is
open and \(G\) acts transitively on \(X\). By taking a very ample
multiple of \(-K_X\), we see that \(G\) is a linear algebraic
group. Its connected solvable radical fixes a point by the Borel
fixed point theorem. By normality it fixes every point of \(X\),
hence is trivial. Therefore \(G\) is semisimple and \(X\simeq G/P\),
where \(P\) is a parabolic subgroup of \(G\).

Conversely, the infinitesimal action of \(G\) on \(G/P\) generates
\(T_{G/P}\). Any globally generated locally free sheaf remains
globally generated for almost all \(s\), as one sees by taking
a thickening of a surjective evaluation homomorphism. Its
Frobenius pullback is also globally generated. This proves
\textup{(3)} \(\Rightarrow\) \textup{(1)}.
\end{proof}

\begin{proof}[Proof of Corollary~\ref{iter}]
If \(T_X\) is \fgg, it is \fg{} by Proposition~\ref{drop}.
Hence \(X\) is a rational homogeneous space by
Theorem~\ref{hom}. Conversely, if \(X\) is a rational homogeneous
space, \(T_X\) is globally generated. Pulling back its evaluation
homomorphism on \(X_s\) by \(F_s^t\), we obtain the assertion for
any \(t\geq1\).
\end{proof}

\begin{rem}
Theorem~\ref{mult} is proved under the nefness assumption on
\(T_X\) after excluding projective space factors. In the proof of
Theorem~\ref{hom} we use \(F^1\GG\)-semipositivity to show that
\(V_x\) has dimension \(\dim X\) at every point. If one
only assumes global generation over a dense open subset of the
reductions, the same evaluation argument gives an open orbit.
\end{rem}

\section{The flag variety of points and lines in the plane}\label{example}

We now return to the example mentioned in the introduction. Let
\[
       X=\{(x,\ell)\in\PP^2\times(\PP^2)^\vee\mid x\in\ell\}
\]
and let \(f:X\to(\PP^2)^\vee\) and \(g:X\to\PP^2\) be the
projections to the line and the point, respectively. Put
\(A=\OO_X(1,1)\). By adjunction \(\omega_X^{-1}\simeq A^{\otimes2}\).
Both \(f\) and \(g\) are \(\PP^1\)-bundles. In particular,
\(\rho(X)=2\), and they are the two elementary contractions of
\(X\). Since \((f,g)\) is not surjective, \(X\) has no projective
space factor. Indeed, for a product of Picard number two the two
projections are the elementary contractions.

\subsection*{Global generation}
The action of \(\mathrm{PGL}_3\) is transitive on \(X\). Hence
\(T_X\) is globally generated and is \fgg{} for any \(t\). We
can also compute the dimension of the space of sections occurring
in Theorem~\ref{mult}. The exact sequence
\[
    0\longrightarrow\OO_{\PP^2\times(\PP^2)^\vee}
     \longrightarrow\OO_{\PP^2\times(\PP^2)^\vee}(1,1)
     \longrightarrow\OO_X(1,1)\longrightarrow0
\]
gives \(h^0(X,A)=8\). Moreover \(\Aut^0(X)=\mathrm{PGL}_3\).
In fact, any element of \(\Aut^0(X)\) preserves both contractions,
and its action on the dual plane is determined by its action on
the plane since it preserves incidence. Thus \(h^0(X,T_X)=8\).
Since these two dimensions are preserved under general
reduction by cohomology and base change, Theorem~\ref{mult} gives
\[
               h^0(X_s,F_s^*T_{X_s}\otimes A_s)=64
\]
for almost all \(s\).

For the family of fibers of \(f\), there is only one member
through a given point \((x,\ell)\in X\). The positive part
at this point is the relative tangent line of \(f\), whose
image under \(dg\) is \(T_{\ell,x}\subset T_{\PP^2,x}\).
Fixing \(x\) and varying \(\ell\), we have
\[
                         \bigcap_{\ell\ni x} T_{\ell,x}=0 .
\]
This is precisely the intersection in Lemma~\ref{inc}.

Notice that the relative tangent lines of \(f\) and \(g\) span
only a plane in the three-dimensional tangent space of \(X\).
Nevertheless, two general points \((x,\ell)\) and \((z,m)\)
can be joined by the following chain of three rational curves
\[
          (x,\ell)\longrightarrow (y,\ell)\longrightarrow
                       (y,m)\longrightarrow (z,m),
             \qquad y=\ell\cap m .
\]
For a fixed \((x,\ell)\) and a general \((z,m)\) the intermediate
points are uniquely determined. Hence the endpoint morphism is
birational and is smooth at a general point. This explains the
use of Lemma~\ref{chains} in the proof of Proposition~\ref{trivial}.

\subsection*{The first cohomology on a ruled surface}
On the other hand, we may write \(X=\PP_{\PP^2}(T_{\PP^2})\)
with projection \(g\). Let \(B\subset\PP^2\) be a line and put
\[
       S=g^{-1}(B)=\PP_B(\OO_B(1)\oplus\OO_B(2)),\qquad
       \pi=g|_S .
\]
Restricting the relative tangent sequence of \(g\) to \(S\), we
obtain
\[
 0\longrightarrow K:=T_{X/\PP^2}|_S\longrightarrow E:=T_X|_S
          \longrightarrow\pi^*(T_{\PP^2}|_B)\longrightarrow0.
\]
The invertible sheaf \(K\) has degree two on each fiber of \(\pi\).
Let \(D\) be the section given by the quotient onto \(\OO_B(1)\).
Then
\[
       K|_D\simeq\mathcal{H}om_{\OO_B}(\OO_B(2),\OO_B(1))
                  \simeq\OO_B(-1),\qquad D^2=-1 .
\]
Taking \(P=K|_D\) and \(m=q=p_s^t\) in
Proposition~\ref{prop:estimate}, for any fixed very ample line
bundle \(L\) on \(S\) we have
\[
 \begin{split}
     h^1(S_s,E_s^{(q)}\otimes L_s)
       &\geq q^2-q(L\cdot D+1)-\binom q2-Cq\\
       &=\frac{q^2}{2}-\left(L\cdot D+\frac12+C\right)q .
 \end{split}
\]
If \(E\) were \ft, we could take \(L=\OO_S(a)\) with a fixed
\(a\gg0\) such that the left hand side vanishes for almost all
\(s\). This contradicts the above inequality. By Lemma~\ref{lem:reg}
we conclude that \(T_X\) is \fgg{} but is not \ft{} for any
positive integer \(t\).

\end{document}